\documentclass[11pt,a4paper]{article}
\usepackage[T1]{fontenc}
\usepackage{lmodern}
\usepackage[english]{babel}
\usepackage[a4paper,left=29mm,right=29mm,top=25mm,bottom=28mm]{geometry}
\usepackage{amsmath,amssymb,amsthm}
\usepackage{enumitem,needspace,tikz,microtype}
\usepackage[numbers,sort&compress]{natbib}
\usepackage{xcolor}
\definecolor{linkblue}{HTML}{214F76}
\usepackage[colorlinks=true,allcolors=linkblue,breaklinks=true]{hyperref}
\hypersetup{pdftitle={Finite Bases and Direct-Control Circuits for Guarded Clones of Many-Valued Operations},
  pdfauthor={Anton A. Esin and Elmira Yu. Kalimulina}}
\newcommand{\doi}[1]{\href{https://doi.org/#1}{doi: \nolinkurl{#1}}}
\newcommand{\FormalizationURL}{https://github.com/ElmiraYuK/jmvlsc-guarded-clones-lean/tree/10dfcff1ac3a9861f69f4ebd2a0ce2883abe0f02}

\newtheorem{theorem}{Theorem}[section]
\newtheorem{lemma}[theorem]{Lemma}
\newtheorem{proposition}[theorem]{Proposition}
\newtheorem{corollary}[theorem]{Corollary}

\theoremstyle{definition}
\newtheorem{notation}[theorem]{Notation}
\newtheorem{definition}[theorem]{Definition}
\newtheorem{example}[theorem]{Example}

\theoremstyle{remark}
\newtheorem{remark}[theorem]{Remark}
\newtheorem*{sidenote}{Remark}

\title{Finite Bases and Direct-Control Circuits for Guarded Clones of Many-Valued Operations}
\author{Anton A. Esin$^{1,2}$\thanks{Email: \texttt{anton.esin@imm.am}.}
  \qquad Elmira Yu. Kalimulina$^{1}$\thanks{Corresponding author. Email: \texttt{elmira.yu.k@gmail.com}.}\\[0.65em]
  {\small $^{1}$Department of Research and Development, Incarnet Math Modelling LTD,}\\
  {\small 32 Komitas Avenue, Yerevan 0012, Armenia}\\
  {\small $^{2}$Smart AIR Lab, Abu Dhabi, United Arab Emirates}}
\date{5 December 2026}
\begin{document}
\raggedbottom
\maketitle

\begin{abstract}
An operation on a finite alphabet has an $S$-guarded input if each
level in $S$ on that input forces a prescribed output in $S$.
For every nonempty proper $S$, the resulting clone has a basis of at
most three operations of arity at most two. Binary arity is necessary;
for $|S|\ge3$, three generators are necessary even with arbitrary
arities. Requiring the original control to enter each gate changes
the optimal universal fan-in to three. With only binary gates the
output factors through the control and one fixed data input.
The direct lift preserves sharing and depth and adds one pin per gate.
For fixed alphabet size $k$ and proper $S$, the worst-case and
almost-everywhere circuit size is $\Theta(k^n/n)$, both over a fixed
finite basis of the clone and over a fixed library of directly
controlled lifts. Guard coordinates can be read from an explicit
truth table, while recognition from an unrestricted circuit is
coNP-complete. A ternary median circuit illustrates these distinctions.
A public Lean~4 archive certifies the algebraic basis bounds and the
direct-control arity obstruction; ancillary proofs check further
structural claims about tables, relations and wiring.
\end{abstract}


\section{Introduction}\label{sec:intro}

Consider a circuit that takes five readings in $E_3=\{0,1,2\}$ and
reports their median. A separate input $e$ selects the operating mode.
At $e=2$ the readings determine the output. At $e=0$ and $e=1$ the
prescribed outputs are $1$ and $0$, respectively, for all readings.
If intermediate signals are also read as outputs, each gate must
respect the same two control levels. One way to meet this requirement
is to wire $e$ directly to every gate. This uses an input at each
gate. We ask how many inputs a gate needs, and whether the answer
changes when a gate may receive its control through an earlier gate.

Let $E_k=\{0,\dots,k-1\}$ and let $S\subseteq E_k$ be non-empty.
A coordinate of an operation is guarded if fixing it at $s\in S$
fixes the output at $\rho(s)$ for some map $\rho:S\to S$. The class
$F_S$ allows both the coordinate and its label $\rho$ to depend on
the operation. Since $\rho(s)$ again belongs to $S$, a guarded output
can activate the guarded coordinate of the next operation. This makes
$F_S$ a clone, a family containing the projections and closed under
superposition. General accounts of clones and expressibility include
\cite{BurrisSankappanavar1981,Lau2006}.

For each non-empty proper $S$, Theorem~\ref{thm:binary-basis}
gives a basis of at most three operations of arity at most two.
This arity is optimal. If $|S|\ge3$, the same basis also has the
smallest possible number of generators, even when their arities are
unrestricted. The construction tests for individual input tuples and
writes their prescribed values. Three operations suffice to recover
all the tests, writes and unary labels. For the lower bound, follow a
guarded coordinate through a composition. The resulting labels must
generate every map from $S$ to itself.
When the original control must enter every gate directly,
Proposition~\ref{prop:direct} gives the sharp bound three. On fixing
that control, each binary gate would have only one input left for data;
even a two-input minimum on an active layer would be impossible.
The direct lift in Theorem~\ref{thm:basis} attains the bound with one
gate for each gate in the original circuit, preserving shared outputs.
Section~\ref{sec:compile} counts the additional input pins and
bounds how many independent data inputs a fixed-depth circuit can use.
Example~\ref{ex:median-circuit} gives the gates for the five readings.
When only a truth table is given, Section~\ref{sec:recognition}
identifies the possible control inputs and the label needed by the
translation. The representation matters: determining membership from a circuit over
an ambient complete library is coNP-complete for every fixed $k$ and proper $S$.
For shared circuits we also obtain a size comparison. At fixed $k$
and proper $S$, almost all $n$-ary guarded tables require
$\Omega(k^n/n)$ gates. A construction sharing restricted truth tables
attains this order even when every gate must receive the primary
control (Proposition~\ref{prop:size-order}).
Section~\ref{sec:rail} uses the median network to turn five quantised
link observations and a supervisory command into a transmission profile
on a moving train. For this particular network we also show that
the arity bound three is attained. Section~\ref{sec:formal} locates
the machine-checked statements for the two wiring models.

A circuit here is a finite directed acyclic graph. Its inputs are
variables, and the output of one gate may feed several others.
In the direct-control model a designated input variable $e$ is wired
to one argument of every gate. We count that argument in the arity.
An input variable can itself be the output without a gate.
For fixed $k,S$, the universal fan-in bound is the least $r$ for
which every guarded function, with any specified guarded coordinate and
its label, has a direct-control realisation of maximum gate arity at most $r$
with that label at every gate.

In the single-level class $F_a$, setting one distinguished input to
$a$ forces the output to be $a$. Thus $F_a=C(\{a\},E_k)$ in the
notation of Markovi\'c, Mar\'oti and McKenzie
\cite[Definition~3.1]{MarkovicMarotiMcKenzie2012}. For a singleton $S$, finite generation at arity at most three is
already in Draganov, and non-finite relatedness is the blocker
result of Markovi\'c, Mar\'oti and McKenzie. Our ordinary-gate
construction gives arity two and at most three gate types uniformly
over all proper $S$; the rank-three lower bound concerns $|S|\ge3$.
Draganov calls the clone for the pair $(S,E_k)$ the \emph{full cube-term blocker
clone} and gives generators of arity at most three, with a common
control input along a chain of ternary gates
\cite[Section~2.2, pp.~19--21]{Draganov2018}. For several levels
a blocker requires the output to belong to $S$ on a guarded input;
membership in $F_S$ also prescribes a constant output on each individual
slice. Esin studied $F_a$ and stated finite-generation results
for $F_a$ and $F_a\cap F_b$ for $a\ne b$
\cite[Definitions~5--6 and Theorems~6--7]{EsinAIMS2025}.
His thesis abstract gives three-valued constructions
\cite[Theorem~9(2), pp.~17--18]{EsinThesis}. Corollary~\ref{thm:intersections}
gives an explicit construction for the intersection with identity
label. The proof printed for Theorem~7 in \cite{EsinAIMS2025}
states closure identities after adjoining constants; here the
generators belong to the intersection itself.

On the Boolean carrier $F_{\{0\}}$ and $F_{\{1\}}$ are the separating clones in Post's lattice,
written $S_1$ and $S_0$ in modern notation and generated respectively by
$x\wedge\neg y$ and $x\to y$ \cite{Post1941,Jonsson2014};
see also \cite[Lemma~3.1]{Jerabek2021}. On larger carriers a label
can permute several guarded levels or identify some of them.
In the terminology of Li et al.\ \cite[Definition~2.1]{LiEtAl2013},
the same coordinate is canalizing for each prescribed input--output
pair $(s,\rho(s))$. Related work gives counts at fixed arity
\cite{LiEtAl2013} and algorithms to recognise and generate multistate
canalizing functions \cite{JiaLi2025}.
Here generation means expressing every member of one clone by
composition of fixed operations in that clone. This
question of generation within a specified clone is distinct from
classifying maximal clones on a finite set
\cite{Rosenberg1965,Rosenberg1970,PinskerRosenberg2002}, counting
them \cite{ROSENBERG19731}, or characterising local maximality
\cite{RosenbergSchweigert1999}.

The relational description in Corollary~\ref{thm:relations} follows
from the cube-term blocker criterion applied to pairs. A retraction
onto two elements transfers the known obstruction to a finite
relational description to every proper $S$.

\section{Preliminaries}\label{sec:prelim}

Throughout, $k\ge2$ and $E_k=\{0,\dots,k-1\}$.

\begin{notation}[Functions, arity, projections]
For $n\ge1$, let $P_k(n)$ be the set of all functions $E_k^n\to E_k$, and put
\[
P_k:=\bigcup_{n\ge1}P_k(n).
\]
For $1\le i\le n$, the $i$th projection is
\[
\pi_i^{(n)}(x_1,\dots,x_n)=x_i.
\]
For $f\in P_k(n)$ we write $\operatorname{ar}(f)=n$.
\end{notation}

\begin{definition}[Superposition and clones]\label{def:clone}
Let $f\in P_k(m)$ and $g_1,\dots,g_m\in P_k(n)$. Their superposition is
\[
\mathbf x\longmapsto f\bigl(g_1(\mathbf x),\dots,g_m(\mathbf x)\bigr).
\]
A class $\mathcal C\subseteq P_k$ is a \emph{clone} if it contains every projection and is closed under superposition. For $G\subseteq P_k$, we denote by $[G]$ the least clone containing $G$~\cite{Lau2006}. A finite set $G\subseteq\mathcal C$ is a \emph{finite basis} of $\mathcal C$ if $[G]=\mathcal C$. We use the term basis in the sense of a generating set. When its cardinality is minimal we say so explicitly.
\end{definition}

\begin{definition}[$a$-absorbing classes]\label{def:Fa}
Let $a\in E_k$. Here absorption refers to a single constant slice of an operation. A coordinate $i$ is \emph{$a$-absorbing} for $f\in P_k(n)$ if
\[
f(x_1,\dots,x_{i-1},a,x_{i+1},\dots,x_n)=a
\]
for all values of the remaining variables. We put
\[
F_a:=\{f\in P_k:\text{$f$ has an $a$-absorbing coordinate}\}.
\]
\end{definition}

\begin{definition}[Majority and choice]\label{def:maj-choice}
A ternary operation $m$ is a \emph{majority operation} if
\[
m(x,x,y)=m(x,y,x)=m(y,x,x)=x
\qquad(x,y\in E_k).
\]
The \emph{choice function} or \emph{multiplexer} is
\[
\varphi(y,x_0,\dots,x_{k-1})=x_y.
\]
\end{definition}

The following finite-chain normal form is a special case of classical
functional-completeness constructions for many-valued logic
\cite{Lau2006,Webb1935}. We give the elementary construction used
by the circuit translation.

\begin{lemma}[A unary--binary basis of the full clone]\label{lem:ambient-basis}
The set of all unary operations on $E_k$, together with the binary
operations $\min$ and $\max$, generates $P_k$ for every $k\ge2$.
\end{lemma}

\begin{proof}
Fix $f\in P_k(n)$. For each $\mathbf a=(a_1,\dots,a_n)\in E_k^n$ and
each $i$, choose the unary map $u_i^{\mathbf a}$ that takes the value $f(\mathbf a)$
at $a_i$ and zero elsewhere. The term
$\min\{u_1^{\mathbf a}(x_1),\dots,u_n^{\mathbf a}(x_n)\}$ takes the value $f(\mathbf a)$ at
$\mathbf a$ and zero at every other input. Taking the maximum of these
terms over $\mathbf a\in E_k^n$ gives $f$. Each minimum and maximum
is formed by iterating its binary operation. This argument includes
the Boolean case $k=2$.
\end{proof}

\section{Main results}\label{sec:main}

\subsection{Parameterised guarded classes}\label{subsec:guarded}

\begin{definition}[The class $F_S$]\label{def:FS}
Let $\varnothing\neq S\subseteq E_k$. A coordinate $i$ is \emph{$S$-guarded} for $f\in P_k(n)$ if there exists a map
\[
\rho_{f,i}\colon S\to S
\]
such that, for every $s\in S$,
\[
f(x_1,\dots,x_{i-1},s,x_{i+1},\dots,x_n)
=\rho_{f,i}(s)
\]
independently of all remaining variables. We call $\rho_{f,i}$ the \emph{guard label}. The class $F_S$ consists of all functions having at least one $S$-guarded coordinate.
\end{definition}

Draganov calls a coordinate with constant slices for $s\in S$
\emph{$S$-unary} \cite[Definition~7, p.~31]{Draganov2018}. Proposition~16 there
characterises a different family: in its non-unary case the image lies
in $S$, essential arity is bounded, and all but possibly one coordinate
are $S$-insensitive. These conditions are absent from $F_S$.
In this terminology $f\in F_S$ exactly when $f$ has an $S$-unary
coordinate and preserves the unary relation $S$. Indeed, evaluating
on $S^n$ places the constant value on each such slice in $S$.
For example, on $E_3$ with $S=\{0,1\}$, the operation $\min(e,x)$
maps $S\times E_3$ into $S$, but its slice $e=1$ takes both $0$ and
$1$. By symmetry the second coordinate also fails. Thus the minimum
belongs to the full blocker clone for $(S,E_3)$ and lies outside $F_S$.

If $S=\{a\}$, the only map $S\to S$ sends $a$ to $a$, and hence
\[
F_{\{a\}}=F_a.
\]

\begin{example}[The multi-level class is not a union of one-level classes]\label{ex:FS-nontrivial}
Let $k=3$, $S=\{0,1\}$, and define
\[
f(e,x)=
\begin{cases}
1,&e=0,\\
0,&e=1,\\
x,&e=2.
\end{cases}
\]
The first coordinate is $S$-guarded with label $\rho(0)=1$ and $\rho(1)=0$, so $f\in F_S$.

The function does not belong to $F_0$. Its first coordinate is not $0$-absorbing because $f(0,x)=1$, and its second coordinate is not $0$-absorbing because $f(0,0)=1$. Similarly, it does not belong to $F_1$: the first coordinate is not $1$-absorbing because $f(1,x)=0$, and the second coordinate is not $1$-absorbing because $f(1,1)=0$. Thus
\[
f\in F_S\setminus(F_0\cup F_1).
\]
Conversely, $F_0\cup F_1$ is not contained in $F_S$ in general. For example, the unary operation $u(0)=0$, $u(1)=u(2)=2$ lies in $F_0$ but not in $F_{\{0,1\}}$.
\end{example}

\begin{lemma}[Closure]\label{lem:FS-closure}
For every non-empty $S\subseteq E_k$, the class $F_S$ is a clone.
\end{lemma}

\begin{proof}
Every projection belongs to $F_S$. Indeed, for $\pi_i^{(n)}$, setting $x_i=s\in S$ gives
\[
\pi_i^{(n)}(x_1,\dots,x_{i-1},s,x_{i+1},\dots,x_n)=s,
\]
so the guard label is $\operatorname{id}_S$.

Let $f\in F_S\cap P_k(m)$ have an $S$-guarded coordinate $i$ with label $\rho_f$, and let $g_1,\dots,g_m\in F_S\cap P_k(n)$. Choose an $S$-guarded coordinate $j$ of $g_i$, with label $\rho_g$. In the superposition
\[
F(\mathbf x)=f\bigl(g_1(\mathbf x),\dots,g_m(\mathbf x)\bigr),
\]
setting $x_j=s\in S$ forces $g_i$ to take the value $\rho_g(s)\in S$, and then forces $F$ to take the value
\[
\rho_f\bigl(\rho_g(s)\bigr).
\]
This value is independent of all remaining variables. Hence $j$ is $S$-guarded for $F$ with label $\rho_f\circ\rho_g$.
\end{proof}

\begin{proposition}[Exclusion of majority and choice]\label{prop:FS-exclude}
For every non-empty $S\subseteq E_k$, the class $F_S$ contains neither a majority operation nor the choice function.
\end{proposition}

Esin treated the zero-level case for voting and the indexed choice
operation \cite[Theorems~2 and~3]{EsinAIMS2025}. In the first part
below only the ternary majority identities are needed.

\begin{proof}
Suppose that a ternary majority operation $m$ belongs to $F_S$, and let $i$ be an $S$-guarded coordinate. Fix $s\in S$ and write $c=\rho(s)$. Choose $t\in E_k$ with $t\neq c$. Set the $i$th argument of $m$ equal to $s$ and the other two arguments equal to $t$. The guard condition gives the value $c$, whereas the majority identities give the value $t$, a contradiction.

Now suppose that the multiplexer $\varphi(y,x_0,\dots,x_{k-1})=x_y$ belongs to $F_S$. If its selector coordinate $y$ were $S$-guarded, then fixing $y=s\in S$ would leave the value $x_s$, which depends on a remaining variable. If a data coordinate $x_j$ were $S$-guarded, then after fixing $x_j=s\in S$ one could choose a selector value different from $j$, and the output would still depend on the corresponding data input. Both possibilities contradict the definition of an $S$-guarded coordinate.
\end{proof}

\begin{sidenote}[Cube terms]
The blocker obstruction of \cite{MarkovicMarotiMcKenzie2012} can
also be seen directly here. The guarded coordinate excludes a cube term of any dimension $d\ge2$.
In the canonical cube identities \cite[Section~1]{KearnesCross},
an idempotent term applied coordinatewise to the $2^d-1$ columns of the formal
$\{x,y\}^d$ cube other than $(y,\ldots,y)$ must return $(y,\ldots,y)$.
Set $x=s\in S$ and choose $y\ne s$. The column supplied to a guarded
argument contains $s$ in some row. In that row the output is
$\rho(s)=s$ by idempotence, contradicting the required value $y$.
\end{sidenote}

\subsection{Labelled guards and finite bases}\label{subsec:bases}

\begin{definition}[Labelled binary guard]\label{def:binary-guard}
Let $\rho\colon S\to S$. Define
\[
\Gamma_{S,\rho}(e,u)=
\begin{cases}
\rho(e),&e\in S,\\
u,&e\notin S.
\end{cases}
\]
Its first coordinate is $S$-guarded with label $\rho$. For $\rho=\operatorname{id}_S$ we write simply $\Gamma_S$.
\end{definition}

The construction below applies this binary operation to one control
input and the output of an ordinary basis operation.

Let $\mathcal G_k$ be a fixed finite basis of the full clone $P_k$, and write $S^S$ for the finite set of all maps $S\to S$. For $g\in\mathcal G_k$ of arity $m$ and $\rho\in S^S$, define the \emph{labelled lift}
\begin{equation}\label{eq:labelled-lift}
\Lambda_{S,\rho}(g)(e,z_1,\dots,z_m)
:=\Gamma_{S,\rho}\bigl(e,g(z_1,\dots,z_m)\bigr).
\end{equation}
Equivalently,
\[
\Lambda_{S,\rho}(g)(e,\mathbf z)=
\begin{cases}
\rho(e),&e\in S,\\
g(\mathbf z),&e\notin S.
\end{cases}
\]

\begin{theorem}[Finite basis]\label{thm:basis}
For every non-empty $S\subseteq E_k$, the class $F_S$ is finitely generated. More precisely,
\[
\mathcal B_S:=
\bigl\{\Lambda_{S,\rho}(g):g\in\mathcal G_k,\ \rho\in S^S\bigr\}
\]
is a finite basis of $F_S$:
\[
[\mathcal B_S]=F_S.
\]
Moreover,
\[
|\mathcal B_S|\le |\mathcal G_k|\,|S|^{|S|},
\]
and every member of $\mathcal B_S$ has arity at most
\[
1+\max_{g\in\mathcal G_k}\operatorname{ar}(g).
\]
In particular, there is a basis with at most $(k^k+2)|S|^{|S|}$
operations, all of arity at most three. The \hyperlink{separatelabels}{separate-label construction} gives
an alternative bound when the control wire may be computed.
\end{theorem}

For $S=\{a\}$, generation by operations of arity at most three
and the use of a common control input already appear in
Draganov's construction \cite[Section~2.2, Fig.~2.3]{Draganov2018}.
Here one original input controls every lifted gate, with a prescribed
label $\rho(s)$ at each guarded level $s$.

\begin{proof}
Every operation $\Lambda_{S,\rho}(g)$ belongs to $F_S$, because its first coordinate is $S$-guarded with label $\rho$. Since $F_S$ is a clone,
\[
[\mathcal B_S]\subseteq F_S.
\]

For the reverse inclusion, fix $f\in F_S\cap P_k(n)$ and choose one
of its guarded coordinates $i$, with label $\rho\colon S\to S$.
For every input $\mathbf a=(a_1,\ldots,a_n)$ we therefore have
$f(\mathbf a)=\rho(a_i)$ whenever $a_i\in S$.
Choose a term $t(y_1,\ldots,y_n)$ over $\mathcal G_k$ representing
$f$; such a term exists because $[\mathcal G_k]=P_k$. If $t=y_j$,
then $f=\pi_j^{(n)}$ already belongs to $[\mathcal B_S]$.

Suppose $t$ contains an operation symbol. Use the original variable $y_i$ as the control at every
node from the outset. With $i$ and $\rho$ fixed, define
\[
T_\rho(y_j)=y_j
\]
and
\[
T_\rho\bigl(g(\sigma_1,\dots,\sigma_m)\bigr)
=
\Lambda_{S,\rho}(g)
\bigl(y_i,T_\rho(\sigma_1),\dots,T_\rho(\sigma_m)\bigr).
\]
Each leaf denotes an $n$-ary projection. At each operation node we
compose a member of $\mathcal B_S$ with $\pi_i^{(n)}$ and the
transformed children. Thus every transformed subterm denotes an
$n$-ary member of $[\mathcal B_S]$, even when $y_i$ also occurs in
a data argument.

Fix $\mathbf a\in E_k^n$. If $a_i\notin S$, we prove
$T_\rho(\sigma)(\mathbf a)=\sigma(\mathbf a)$ for each subterm
$\sigma$ by induction. At a leaf, both sides are the same input.
At a node $g(\sigma_1,\ldots,\sigma_m)$ the lift receives $a_i$
as its first input, so it applies $g$ to the values of the transformed
children. By the induction hypothesis these are the original child
values. At the root we obtain $T_\rho(t)(\mathbf a)=f(\mathbf a)$.

If $a_i\in S$, the lift at the root returns $\rho(a_i)$ for every
choice of its data arguments. The guard condition on $f$ gives the
same value. No hypothesis on the values of the children on these
layers is needed. The two cases give $T_\rho(t)=f$, so
$f\in[\mathcal B_S]$.

For a circuit with shared gates, perform the same replacement once
per gate in topological order. Each transformed output is sent to all
its former destinations. The induction on active inputs is unchanged,
and the transformed circuit has the same number of operation gates.

There are $|S|^{|S|}$ labels, and a lift adds one input to the
underlying operation. Lemma~\ref{lem:ambient-basis} supplies a choice of
$\mathcal G_k$ with $k^k$ unary and two binary operations.
\end{proof}

\begin{sidenote}[Generating the labels separately]\hypertarget{separatelabels}{}
For ordinary clone generation the labels can be generated separately.
Let $\mathcal H$ generate the transformation monoid $S^S$ under composition,
and let $\widetilde\mu$ extend $\mu\in\mathcal H$ by fixing $E_k\setminus S$.
Use the $|\mathcal G_k|$ identity-labelled lifts and these $|\mathcal H|$
unary operations. For a target with control $e$ and label $\rho$,
compute $z=\widetilde\rho(e)$ by composing the extensions of
generators. Replace each operation in an ambient term for the target
by its identity-labelled lift with control $z$, preserving the original
variables at the leaves. At an active input $z=e$ and all original
operations are evaluated. On a guarded input each lifted gate
returns $z=\rho(e)$. A term consisting of a variable is already
a projection. This proves the bound $|\mathcal G_k|+|\mathcal H|$.
Here a computed control wire is allowed. For $|S|\ge3$ a full cycle
and a transposition of two consecutive points generate every
permutation. Adjoining a map that sends one point to another and
fixes the rest generates all transformations: its conjugates can
collapse each fibre onto one representative, after which a permutation
takes the representatives to their target values. For two points a
swap and one collapse suffice; for one point the identity needs no
generators. Webb's single binary generator of $P_k$ \cite{Webb1935}
therefore yields a basis with one ternary lift and at most three
unary operations.
\end{sidenote}

\begin{example}[Lifting a nested term]\label{ex:nested-lift}
Take $f$ from Example~\ref{ex:FS-nontrivial}. Let $u(0)=1$ and
$u(1)=u(2)=0$, and let $v(0)=v(1)=0$ and $v(2)=2$. Then
\[
t(e,x)=\max\bigl(u(e),\min(v(e),x)\bigr)
\]
represents $f$, since its three sections at $e=0,1,2$ are respectively
$1$, $0$, and $x$.
For the label $\rho$ exchanging $0$ and $1$, write $\Lambda(g)$ for
$\Lambda_{S,\rho}(g)$ in this example. To evaluate the transformed
term, denote the values at its four operation nodes by
\begin{align*}
U&=\Lambda(u)(e,e), & V&=\Lambda(v)(e,e),\\
M&=\Lambda(\min)(e,V,x), & R&=\Lambda(\max)(e,U,M).
\end{align*}
In $\Lambda(u)(e,e)$, the first $e$ is the shared control and the second
is the original argument of $u$. Table~\ref{tab:trace} gives the
values for every $x\in E_3$.\par
\begin{table}[htbp]
\caption{Values at the four lifted nodes in Example~\ref{ex:nested-lift}.}\label{tab:trace}
\centering
\(
\begin{array}{c|cccc}
e & U & V & M & R=T_\rho(t)(e,x)\\ \hline
0 & 1 & 1 & 1 & 1\\
1 & 0 & 0 & 0 & 0\\
2 & 0 & 2 & x & x
\end{array}
\)
\end{table}
For $e=2$, the data pass through the lifted gates, giving
$M=\min(2,x)=x$ and $R=\max(0,x)=x$. For $e=0$ the lifted node
$V=1$ differs from the original $v(0)=0$, and the raw input $x$
can still take any value. The root nevertheless returns $\rho(0)=1$.
The row $e=1$ similarly gives $\rho(1)=0$. Thus the output agrees
with $f$ on every layer.
\end{example}

\begin{remark}[Extreme guard set]\label{rem:extreme-S}
If $S=E_k$, an operation belongs to $F_S$ exactly when it is a unary
map applied to one coordinate. Thus the unary maps generate
$F_{E_k}$, including its constant operations.
\end{remark}

\subsection{Two one-level absorbing conditions}\label{subsec:intersections}

\begin{corollary}[An explicit basis for $F_a\cap F_b$]\label{thm:intersections}
Let $a\neq b$ and put $S=\{a,b\}$. Then
\[
F_a\cap F_b
=
\left[
\bigl\{\Lambda_{S,\operatorname{id}_S}(g):g\in\mathcal G_k\bigr\}
\right].
\]
The displayed lifts can be chosen to have arity at most three.
There is also a basis of maximum arity at most two.
\end{corollary}

\begin{proof}
An $a$-absorbing coordinate and a $b$-absorbing coordinate of the
same operation must coincide. Otherwise the tuple that sets these
coordinates to $a$ and $b$, respectively, would force two distinct
outputs. Thus $F_a\cap F_b$ consists exactly of operations with an
$S$-guarded coordinate whose label is $\operatorname{id}_S$.

Each displayed generator lies in $F_a\cap F_b$, which is an intersection
of clones. Conversely, apply the term transformation in
Theorem~\ref{thm:basis} with the common absorbing coordinate as the
control and with $\rho=\operatorname{id}_S$. A term consisting of one
variable already represents a projection. Every other term is
represented by its transform using only lifts with this fixed label.
The bound for the lifts follows from Lemma~\ref{lem:ambient-basis}.
The binary bound follows from the identity-label construction in
Theorem~\ref{thm:binary-basis} below for proper $S$. When $S=E_k$
and the label is the identity, the class consists of the projections.
\end{proof}

\begin{sidenote}[A correction concerning two absorbing levels]
In the proof of Proposition~1, Esin \cite[p.~10017]{EsinAIMS2025} writes
$F_a\cap F_b=\{x\}$, where $x$ denotes the identity. In our
positive-arity convention the intersection over \emph{all} levels
consists of the projections of every arity, by the preceding coordinate
argument. For two distinct levels $a,b$ and $k\ge3$, choose
$c\notin\{a,b\}$. The binary guard $\Gamma_{\{a,b\}}$ lies in
$F_a\cap F_b$. It depends on the second input because its $c$-section
passes that input unchanged. It depends on the first because
$\Gamma_{\{a,b\}}(a,c)=a$ and
$\Gamma_{\{a,b\}}(c,c)=c$. Thus the identity used in that proof fails for two levels when $k\ge3$.
The proposition's conclusion on adjoining an external constant $c$
still holds. Fixing the control of the identity-labelled lift of any
operation $g$ at $c$ recovers $g$.
\end{sidenote}

\Needspace{7\baselineskip}
\subsection{A median circuit with a common control}\label{subsec:circuit}

\begin{example}[Five readings and a common control]\label{ex:median-circuit}
Take $E_3=\{0,1,2\}$, $S=\{0,1\}$ and $\rho(0)=1$, $\rho(1)=0$.
We construct a six-input operation $D(e,x_1,\ldots,x_5)$ whose active
section $D(2,x_1,\ldots,x_5)$ is the median. In particular, if three
readings agree, this output has their common value whatever the other
two readings are. We require every intermediate gate to give
$\rho(e)$ when $e\in S$.

Figure~\ref{fig:median} shows the data paths. Each of its ten gates
applies $\Lambda_{S,\rho}(\min)$ or $\Lambda_{S,\rho}(\max)$ to $e$
and two data inputs. Thus two ternary basis operations suffice.
Each of the signals $u$ and $v$ feeds both $L$ and $H$.

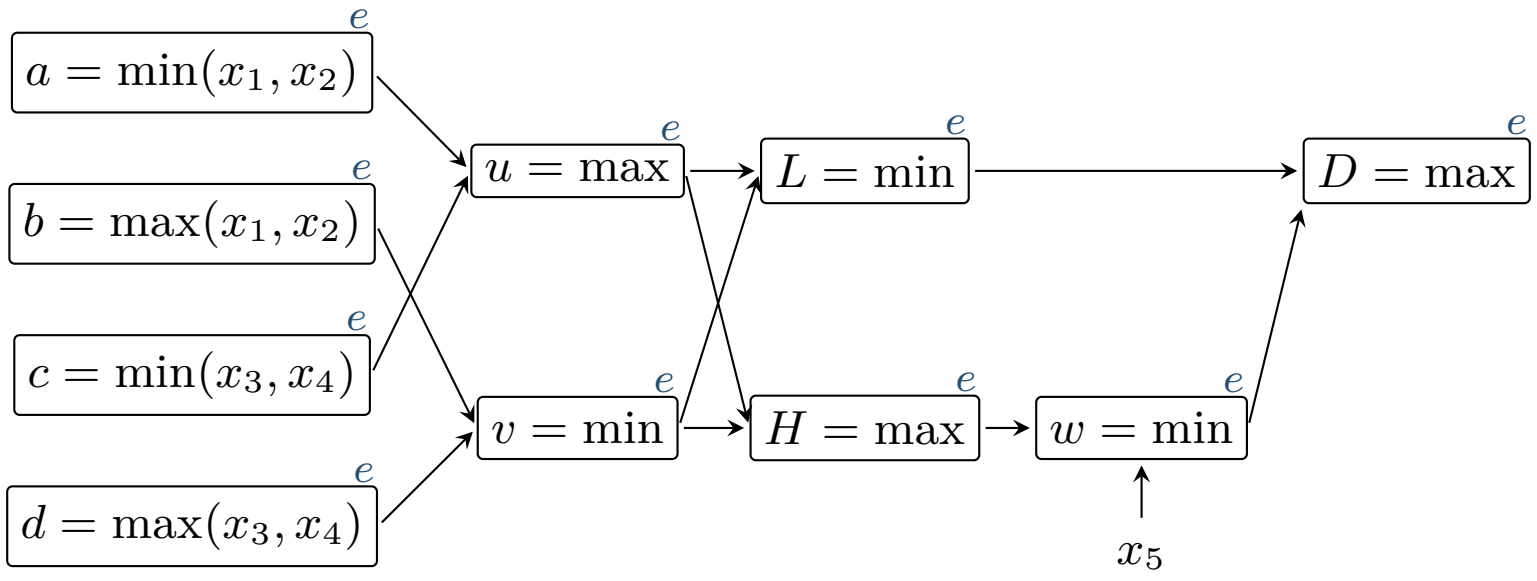
\begin{figure}[htbp]
\centering
\begin{tikzpicture}[x=1cm,y=1cm,gate/.style={draw,rounded corners=1pt,
    inner xsep=2.5pt,inner ysep=3pt,fill=white,font=\footnotesize},
    wire/.style={->,>=stealth,thin,shorten >=1pt,shorten <=1pt}]
  \node[gate] (a) at (0,1.5) {$a=\min(x_1,x_2)$};
  \node[gate] (b) at (0,0.5) {$b=\max(x_1,x_2)$};
  \node[gate] (c) at (0,-0.5) {$c=\min(x_3,x_4)$};
  \node[gate] (d) at (0,-1.5) {$d=\max(x_3,x_4)$};
  \node[gate] (u) at (2.55,0.85) {$u=\max$};
  \node[gate] (v) at (2.55,-0.85) {$v=\min$};
  \node[gate] (l) at (4.45,0.85) {$L=\min$};
  \node[gate] (h) at (4.45,-0.85) {$H=\max$};
  \node[gate] (w) at (6.28,-0.85) {$w=\min$};
  \node[font=\footnotesize] (x) at (6.28,-1.7) {$x_5$};
  \node[gate] (out) at (8.1,0.85) {$D=\max$};
  \draw[wire] (a.east) -- (u.west);
  \draw[wire] (c.east) -- (u.west);
  \draw[wire] (b.east) -- (v.west);
  \draw[wire] (d.east) -- (v.west);
  \draw[wire] (u.east) -- (l.west);
  \draw[wire] (v.east) -- (l.west);
  \draw[wire] (u.east) -- (h.west);
  \draw[wire] (v.east) -- (h.west);
  \draw[wire] (l.east) -- (out.west);
  \draw[wire] (h.east) -- (w.west);
  \draw[wire] (x.north) -- (w.south);
  \draw[wire] (w.east) -- (out.south west);
  \foreach \g in {a,b,c,d,u,v,l,h,w,out}{
    \node[above left,inner sep=.5pt,font=\scriptsize,text=linkblue]
      at (\g.north east) {$e$};}
\end{tikzpicture}
\caption{Data paths for the guarded median. Each box also receives the
same control input, indicated by $e$ above each box. The first four
boxes name their primary inputs explicitly. Figure~\ref{fig:lift-fanout}
shows the control wiring on a three-gate subcircuit.}\label{fig:median}
\end{figure}

At $e=2$ each box computes the indicated ordinary minimum or maximum.
The first two pairs of readings are sorted as $a\le b$ and $c\le d$.
Removing one smallest and one largest value from these four leaves
$u=\max(a,c)$ and $v=\min(b,d)$, in either order. Hence
$L=\min(u,v)$ and $H=\max(u,v)$ are the second and third order
statistics of the first four readings, including ties. Inserting $x_5$
makes the median $L$ if $x_5\le L$, $x_5$ if $L\le x_5\le H$, and
$H$ if $x_5\ge H$. The last two boxes compute exactly this value as
$\max(L,\min(H,x_5))$. For readings $(0,0,2,2,1)$ we obtain
$(u,v)=(2,0)$, $(L,H)=(0,2)$ and $D=1$.

At $e=0$ every gate outputs $1$, and at $e=1$ every gate outputs $0$.
Thus $D\in F_S$. Fixing $(e,x_4,x_5)=(2,0,2)$ gives the ternary median
on $(x_1,x_2,x_3)$. This majority section is consistent with
Proposition~\ref{prop:FS-exclude}: the constant operation with value
$2$ lies outside $F_S$.
\end{example}

\subsection{Size and arity of a generating set}\label{sec:optimal}

\begin{theorem}[Basis size and optimal arity]\label{thm:binary-basis}
For every non-empty proper $S\subset E_k$, the clone $F_S$ has a
basis of at most three operations of arity at most two. The least
possible maximum arity is two. If $|S|\ge3$, the minimum number of
generators is three, even when their arities are unrestricted.

For $S=E_k$, unary operations suffice. The minimum number of generators
is three for $k\ge3$ and two for $k=2$.
\end{theorem}

\begin{proof}
Assume first that $S$ is proper. Write $T=E_k\setminus S$, and
choose $s_0\in S$ and $c\in T$.

\smallskip
\noindent\emph{Synthesis by tests and writes.}
For $a,b\in E_k$ define
\[
 \tau_a(z,x)=
 \begin{cases}z,&z\in S,\\c,&z\in T,\ x=a,\\s_0,&z\in T,\ x\ne a,\end{cases}
 \qquad
 W_b(r,p)=
 \begin{cases}b,&r\in T,\ p=c,\\r,&\text{otherwise}.\end{cases}
\]
Both operations have the identity label on their first coordinate.
For each $\rho:S\to S$ let $\widetilde\rho$ be its unary extension
fixing $T$. We first show that these tests, writes and extensions
generate $F_S$.

Let $f$ have guarded coordinate $i$ with label $\rho$. Put $e=x_i$
and $z=\widetilde\rho(e)$. For each input tuple $A$ with $A_i\notin S$,
form the tests $\tau_{A_j}(z,x_j)$ for $1\le j\le n$. Combine them by
iterating $\tau_c$ to obtain $M_A$; one test suffices when $n=1$.
On an active input ($e\notin S$), $z=e$ and the tests take values
in $\{s_0,c\}$. On this pair of values $\tau_c$ returns $c$ exactly
when both arguments are $c$. Hence $M_A=c$ on $A$ and $M_A=s_0$
on every other active input. At a guarded input, every test and
every combining gate returns $z=\rho(e)$.

Start with $r=z$. For every such tuple $A$, in
any fixed order, replace $r$ by $W_{f(A)}(r,M_A)$. If $e\in S$,
the initial value $\rho(e)$ is preserved. On an input $B$ with
$B_i\notin S$, only $M_B$ equals $c$. Until its update, $r=B_i$
lies outside $S$; the update writes $f(B)$. All later markers equal
$s_0$ and preserve this value, including when $f(B)\in S$. The final
term therefore computes $f$. For the identity label $z=e$ and the
$2k$ binary operations $\tau_a,W_b$ suffice on their own. Their
superpositions still have an identity-labelled guarded coordinate
by the composition argument in Lemma~\ref{lem:FS-closure}.

\smallskip
\noindent\emph{Three generators.}
Choose cycles $u$ on $S$ and $v$ on $T$, taking the identity on a
singleton. Let $\alpha$ act as $u$ on $S$ and $v$ on $T$. When
$|S|\ge2$, put $q=u^{-1}(s_0)$. Let $\beta$ swap $q$ and $s_0$,
and let $\lambda$ send $q$ to $s_0$, each fixing every other point.
For $|S|=1$ take $\beta=\lambda=\mathrm{id}$. In all cases $\lambda$
fixes $s_0$ and $T$ pointwise. Write $t=\tau_{s_0}$. The generating operations are
\[
 J(z,x)=\lambda(t(z,x)),\quad
 H(r,p)=\beta(W_{s_0}(r,p)),\quad
 G(r,p)=\alpha(W_c(r,p)).
\]
Their first coordinates are guarded, with labels
$\lambda|_S,\beta|_S,\alpha|_S$, respectively. Only $J,H,G$ are
taken as generators. We now recover the auxiliary operations as terms.

First, $G(x,x)=\alpha(x)$ since $W_c(x,x)=x$. Also
$H(x,J(x,x))=\beta(x)$, since $J(x,x)$ belongs to $S$:
it is $\lambda(x)$ on $S$ and $s_0$ on $T$. The inverses of $\alpha$
and $\beta$ are powers of these permutations. Thus
$W_c=\alpha^{-1}\circ G$ and $W_{s_0}=\beta^{-1}\circ H$ are available.

Put $P=J(z,x)$ and $N=J(z,P)$. For $z\in T$, the pair $(P,N)$ is
$(c,s_0)$ if $x=s_0$ and $(s_0,c)$ otherwise. Consequently
\[
 t(z,x)=W_c\bigl(W_{s_0}(z,N),P\bigr).
\]
Indeed, on $T$ exactly one write is enabled and it gives the required
marker. On $S$ both writes preserve $z$. Next put $h(z)=t(z,t(z,z))$.
This is $z$ on $S$ and $c$ on $T$. Then
\[
 \tau_c(z,x)=t\bigl(z,W_{s_0}(h(z),x)\bigr).
\]
For $z\in T$ the inner write returns $s_0$ exactly when $x=c$.
For $z\in S$ the outer test returns $z$.

For $a\in E_k$ let $d_a=s_0$ if $a\in S$ and $d_a=c$ otherwise.
Some power $\pi$ of $\alpha$ takes $a$ to $d_a$, and a possibly
different power $\sigma$ takes $d_b$ to $b$. Hence
\[
 \tau_a(z,x)=\tau_{d_a}(z,\pi(x)),\qquad
 W_b(r,p)=\sigma\bigl(W_{d_b}(\sigma^{-1}(r),p)\bigr).
\]
Both permutations preserve the two blocks. The marker $p$ reaches
the write unchanged. This obtains every test and write before any
use of $\lambda$ as a unary term.

To recover $\lambda$, start with $r=J(x,J(x,x))$. Its value is
$\lambda(x)$ for $x\in S$ and $c$ for $x\in T$. For each $b\in T$
in turn, replace $r$ by $W_b(r,\tau_b(x,x))$. All writes preserve
the initial value on $S$. On $T$ only the write for $b=x$ is
enabled, and it sets the register to $x$. The resulting unary term
is therefore $\lambda$ on all of $E_k$.

If $|S|\ge2$, the conjugates $\alpha^j\beta\alpha^{-j}$ swap
successive points of $S$ and fix $T$ pointwise. They generate all
permutations of $S$ fixing $T$. Conjugating $\lambda$ by these
permutations gives every elementary collapse on $S$ fixing $T$.
For a given $\rho:S\to S$, collapse each fibre onto a representative.
The assignment of the representatives to their distinct target values
extends to a permutation of $S$. This gives $\widetilde\rho$. If
$|S|=1$ the only extension needed is the identity. We have now
recovered every operation in the synthesis above from $J,H,G$.

\smallskip
\noindent\emph{Lower bounds.}
For $f\in F_S$ let $\delta_f(s)=f(s,\ldots,s)$ for $s\in S$.
This is the label of any guarded coordinate of $f$. If $i$ is such
a coordinate, then for any $g_1,\ldots,g_n\in F_S$ of equal arity,
\[
 \delta_{f(g_1,\ldots,g_n)}=\delta_f\circ\delta_{g_i}.
\]
Indeed $g_i(s,\ldots,s)\in S$ determines the value of $f$ on the
diagonal. Projections have identity label, and every map
$\rho:S\to S$ occurs as $\delta_{\widetilde\rho}$. Thus the labels
of any generating set must generate the full transformation monoid
on $S$. For $|S|\ge3$ this monoid has rank three
\cite[p.~395]{GomesHowie1987}. A composition containing a non-invertible
map cannot be a permutation, and the symmetric group on $S$ is not
cyclic. At least two permutation labels and one non-invertible label
are therefore necessary, whatever the arities of the generators.

For proper $S$, the guard $\Gamma_S$ depends on both arguments, since
$\Gamma_S(c,x)=x$ and $\Gamma_S(s_0,c)=s_0\ne c=\Gamma_S(c,c)$.
Unary operations and projections generate only operations depending on
at most one argument. This proves the lower bound on maximum arity.

Finally, when $S=E_k$, every operation is a unary map applied to a
projection (Remark~\ref{rem:extreme-S}). A cycle, a transposition of
neighbours and an elementary collapse generate all unary maps by the
argument above. The same diagonal lower bound applies for $k\ge3$.
For $k=2$ a swap and a constant map suffice, and both a permutation
other than the identity and a non-invertible label are necessary.
\end{proof}

\paragraph{A sharp four-valued example.}
Take $E_4=\{0,1,2,3\}$, $S=\{0,1,2\}$, $s_0=0$ and $c=3$.
Choose $\alpha=(0\,1\,2)$, $\beta=(0\,2)$, and let $\lambda$
send $2$ to $0$, fixing all other points. Substitution into the
construction gives the following binary tables. Each four-digit string
lists the outputs as the second argument runs from $0$ to $3$.
\begin{center}
\begin{tabular}{c|cccc|l}
 & row $0$ & row $1$ & row $2$ & row $3$ & diagonal label on $S$ \\
\hline
$J$ & 0000 & 1111 & 0000 & 3000 & collapse $2\mapsto0$ \\
$H$ & 2222 & 1111 & 0000 & 3332 & transposition $(0\,2)$ \\
$G$ & 1111 & 2222 & 0000 & 3333 & cycle $(0\,1\,2)$
\end{tabular}
\end{center}
Here $G(r,p)=\alpha(r)$ uses just its first input. The three tables
generate $F_S$ by the construction above. Even allowing gates of
unrestricted arity, two generators could not supply both the
permutation group on $S$ and a singular transformation. Thus the
smallest carrier on which the rank-three lower bound applies already
exhibits it with two genuinely binary gates and one unary gate type.

\subsection{Defining relations}\label{sec:relations}

An operation preserves an $r$-ary relation if applying it row by row
to a matrix whose columns belong to the relation gives another column
in the relation. Write $\operatorname{Pol}(\mathcal R)$ for the clone
of operations preserving all relations in $\mathcal R$. A clone is
\emph{finitely related} if a finite family of relations defines it in
this way. For $d\ge 1$ put
\[
 R_d=\{(u_1,v_1,\ldots,u_d,v_d):u_j=v_j\in S
                         \text{ for some }j\}.
\]
On grouping entries in pairs, $R_d$ is the $d$-dimensional symmetric
cross on $E_k^2$ with base $\Delta_S=\{(s,s):s\in S\}$.
We apply the cube-term blocker criterion of Markovi\'c, Mar\'oti and
McKenzie~\cite[Definition~3.1 and Lemma~3.2]{MarkovicMarotiMcKenzie2012}
to operations acting coordinatewise on these pairs. For $1<|S|<k$
and $d\ge2$, Draganov's relation $E_d^B$ with $B=S$ is the
restriction of $R_d$ to $S^{2d}$
\cite[Section~3.4.1]{Draganov2018}; Draganov's remark after Proposition~16 identifies preservation of
the restricted relation for $d\ge3$ with preservation of $S$ and
essential unarity on $S$. In $R_d$ the other pairs range freely over
$E_k^2$. For the
idempotent symmetric-cross criterion, see also
\cite[Lemma~2.1(5)]{KearnesCross}.

\begin{corollary}[Defining relations and finite relatedness]\label{thm:relations}
For every non-empty $S\subseteq E_k$,
$F_S=\operatorname{Pol}(\{R_d:d\ge1\})$.
In arity $n\ge1$ the single relation $R_n$ suffices to test
membership in $F_S$. The clone $F_S$ is finitely related exactly
when $S=E_k$.
\end{corollary}

\begin{proof}
Write $A=E_k$. An $n$-ary operation $f$ on $A$ acts on pairs by
\[
 f^{(2)}\big((u_1,v_1),\ldots,(u_n,v_n)\big)
   =\big(f(\mathbf u),f(\mathbf v)\big).
\]
A guarded argument takes every pair $(s,s)\in\Delta_S$ to an
output pair in $\Delta_S$ regardless of the other pairs. This gives
preservation of every $R_d$. Conversely, if an $n$-ary $f$ has no
guard, choose for each $i$ two rows $x^i,y^i$ with
$x^i_i=y^i_i\in S$ but $(f(x^i),f(y^i))\notin\Delta_S$.
Such rows exist: otherwise the common output on each slice would
give a label into $S$. For each input position $l$, the column
$(x^1_l,y^1_l,\ldots,x^n_l,y^n_l)$ lies in $R_n$ by its $l$th
pair. Their rowwise image has no pair in $\Delta_S$, contradicting
preservation of $R_n$. This specialises the matrix argument in the proof of
\cite[Lemma~3.2]{MarkovicMarotiMcKenzie2012} to diagonal pairs.

For a singleton $S=\{a\}$, the clone $F_a$ on $A$ is the full
blocker clone $C(\{a\},A)$ and is not finitely related by
\cite[Lemma~3.3]{MarkovicMarotiMcKenzie2012}. Its defining crosses
on $A$ are $Q_m(a)=\{\mathbf u\in A^m:u_j=a\text{ for some }j\}$.
The clones $\operatorname{Pol}(Q_m(a))$ form a strictly descending
chain~\cite[Proposition~17]{Behrisch2019}.

For any non-empty proper $S$, choose $s\in S$, $c\in A\setminus S$
and let $B=\{s,c\}$. The retraction $e\colon A\to B$ mapping $S$
to $s$ and $A\setminus S$ to $c$ belongs to $F_S$. Given
$g\colon B^n\to B$, extend it to $A$ by
$\widehat g(x_1,\ldots,x_n)=g(e(x_1),\ldots,e(x_n))$.
If $g$ has an $s$-absorbing coordinate, that coordinate guards
$\widehat g$ with the constant label $s$. Conversely, at a guarded
coordinate of $\widehat g$, setting the input to $s$ forces the
output into $S\cap B=\{s\}$. Restricting to $B^n$ shows that $g$
has an $s$-absorbing coordinate.

Suppose a finite family of relations $T_j\subseteq A^{r_j}$ defines
$F_S$. Since $e$ preserves each $T_j$ and fixes $B$ pointwise,
its coordinatewise image of $T_j$ is exactly $T_j^B=T_j\cap B^{r_j}$.
If $\widehat g$ preserves $T_j$, restriction shows that $g$ preserves
$T_j^B$. If $g$ preserves $T_j^B$, applying $e$ to columns in $T_j$
puts them in $T_j^B$, where rowwise application of $g$ gives an
output in $T_j^B\subseteq T_j$. Hence $\widehat g$ preserves $T_j$.
The relations $T_j^B$ would therefore define $C(\{s\},B)$, contrary
to the singleton case on $B$.

Finally, for $S=A$ the clone $F_A$ consists of the essentially
unary operations, including constants (Remark~\ref{rem:extreme-S}).
The single four-ary relation $R_2$, given by $u_1=v_1$ or $u_2=v_2$,
defines this clone by P\"oschel and Kalu\v{z}nin's
criterion~\cite[Lemma~1.3.1]{PoeschelKaluznin1979}. See also the
proof of Claim~2.4 in~\cite{KearnesSzendrei}. In this case the full
blocker clone $C(\Delta_A,A^2)$ on the square is still non-finitely
related by~\cite[Lemma~3.3]{MarkovicMarotiMcKenzie2012}. Restriction
to operations induced by $f$ on pairs is therefore essential here.
\end{proof}

\paragraph{The dimension in the single-arity test.}
The bound $d=n$ is sharp within this family of tests, already for
$E_2$ and $S=\{0\}$. For $n\ge2$ let $h_n$ output one exactly on
inputs containing at most one zero. If $d<n$ and a matrix violated
preservation of $R_d$, choose from each of its $d$ output pairs a row
whose output is one. Each chosen input row has at most one zero. Yet
every input column must have a $(0,0)$ pair and hence a zero in some
chosen row. Covering $n$ columns with fewer than $n$ such rows is
impossible. For $d=n$, use as pair $i$ two copies of the row with
its only zero at position $i$. All columns lie in $R_n$ and the
output is entirely ones. The ancillary proof of both statements is
in \texttt{ArityCross.lean}. The analogous strict hierarchy for
Boolean separating clones is classical \cite[Proposition~17]{Behrisch2019}.

\subsection{Arity with a direct control wire}

\begin{proposition}[Sharp arity with direct control]\label{prop:direct}
Let $e$ be a guarded coordinate of $f\in F_S$ with label $\rho$.
There is a circuit computing $f$ with $e$ wired to every gate,
with gate arity at most three, and with every gate output equal to
$\rho(e)$ whenever $e\in S$. For proper $S$ the arity bound three is
optimal under the direct-control rule of Section~\ref{sec:intro}.
Specifically, no choice of gates of arity at most two computes
$\Lambda_{S,\operatorname{id}_S}(\min)$ with $e$ wired to every gate.
\end{proposition}

\begin{proof}
Apply Theorem~\ref{thm:basis} with the unary maps, minimum and maximum
of Lemma~\ref{lem:ambient-basis}. Each lifted gate receives $e$ and
therefore has the required value on every guarded layer.
For the lower bound, fix $c\in E_k\setminus S$ and set $e=c$.
A gate of arity at most two has at most one other input. Induction in
topological order shows that each signal on this layer depends on at
most one data variable. Yet
$\Lambda_{S,\operatorname{id}_S}(\min)(c,x,y)=\min(x,y)$ depends
on both $x$ and $y$.
\end{proof}

\subsection{Gate count, depth and wiring cost}\label{sec:compile}

Suppose a circuit for a data-processing task is already available.
The direct lift can reuse its topology. Represent the circuit by a
list of gates in topological order. Each entry specifies an operation
$g_v$ and an ordered list of source wires; a source may occur more
than once. Let $N$ be the number of gates and
$P=\sum_v\operatorname{ar}(g_v)$ the number of gate input pins.
Primary inputs have depth zero. Each gate has depth one plus the
maximum depth of its sources. A wire may feed any number of pins
at unit logical depth for the receiving gate; wires and their
branches count as zero gates.

Fix a primary input $e$ and a label $\rho:S\to S$.
Replace each entry $(g_v;w_1,\ldots,w_m)$ by
\[
  \bigl(\Lambda_{S,\rho}(g_v);\,e,w_1,\ldots,w_m\bigr).
\]
Every old source index still denotes the corresponding signal, even
when two gates read the same earlier result or $e$ also occurs among
the original data arguments. For $e\notin S$, induction along the
list gives the old value at every wire. For $e=s\in S$, every gate
outputs $\rho(s)$, while the primary inputs retain their values.
Thus a designated output already satisfying the guard is preserved
on all inputs. Alternatively, starting from a circuit for an arbitrary
data operation $h(\mathbf x)$, take $e$ as a fresh input. A gate
computing $h$ becomes an output computing $\Gamma_{S,\rho}(e,h(\mathbf x))$.
If $h$ is supplied as a bare input wire, one binary guard gate suffices
for this latter construction.

The lifted list has exactly $N$ gates and $P+N$ input pins. At each
gate only one predecessor of depth zero is added, so every old wire
retains its depth. A fixed library that supplies each lift as a
primitive therefore permits construction of the new list in
$O(P+N)$ source-index operations. With a nonempty gate list and
maximum original arity $r$, the transformed list has maximum arity
$r+1$. For instance, the ten-gate median of
Example~\ref{ex:median-circuit} has twenty data pins, ten control
pins and five layers of gates. These counts concern a logical network
with unrestricted fan-out; buffering, routing distance and the
internal implementation of a lifted primitive require a hardware
cost model.

\begin{figure}[htbp]
\centering
\begin{tikzpicture}[x=1cm,y=1cm,>=stealth,
  logic/.style={draw,rounded corners=1.5pt,minimum width=1.35cm,
    minimum height=.64cm,fill=white},
  data/.style={->,semithick},ctrl/.style={densely dashed,semithick}]
  \node (x) at (0.1,.45) {$x$};
  \node (y) at (0.1,-.45) {$y$};
  \node (e) at (0.1,1.9) {$e$};
  \node[logic] (g) at (2,0) {$\widehat g$};
  \node[logic] (h) at (4.8,.64) {$\widehat h$};
  \node[logic] (k) at (7.2,-.64) {$\widehat k$};
  \draw[data] (x.east) -- ([yshift=2mm]g.west);
  \draw[data] (y.east) -- ([yshift=-2mm]g.west);
  \draw[semithick] (g.east) -- (3.25,0);
  \fill (3.25,0) circle (1.4pt);
  \draw[data] (3.25,0) |- (h.west);
  \draw[data] (3.25,0) |- (k.west);
  \draw[data] (h.east) -- ++(.5,0) node[right] {$u$};
  \draw[data] (k.east) -- ++(.5,0) node[right] {$v$};
  \draw[ctrl] (e.east) -- (7.2,1.9);
  \foreach \x in {2,4.8} {\fill (\x,1.9) circle (1.3pt);}
  \draw[ctrl,->] (2,1.9) -- (g.north);
  \draw[ctrl,->] (4.8,1.9) -- (h.north);
  \draw[ctrl,->] (7.2,1.9) -- (k.north);
\end{tikzpicture}
\caption{Lifting a shared subcircuit. Solid lines carry the original
data. The dashed line carries the same primary input to all three
gates, with $\widehat g=\Lambda_{S,\rho}(g)$ and likewise for
$h,k$. On an active layer $u=h(g(x,y))$ and $v=k(g(x,y))$ share one
evaluation of $g$. On a guarded layer all three gate outputs coincide.}
\label{fig:lift-fanout}
\end{figure}
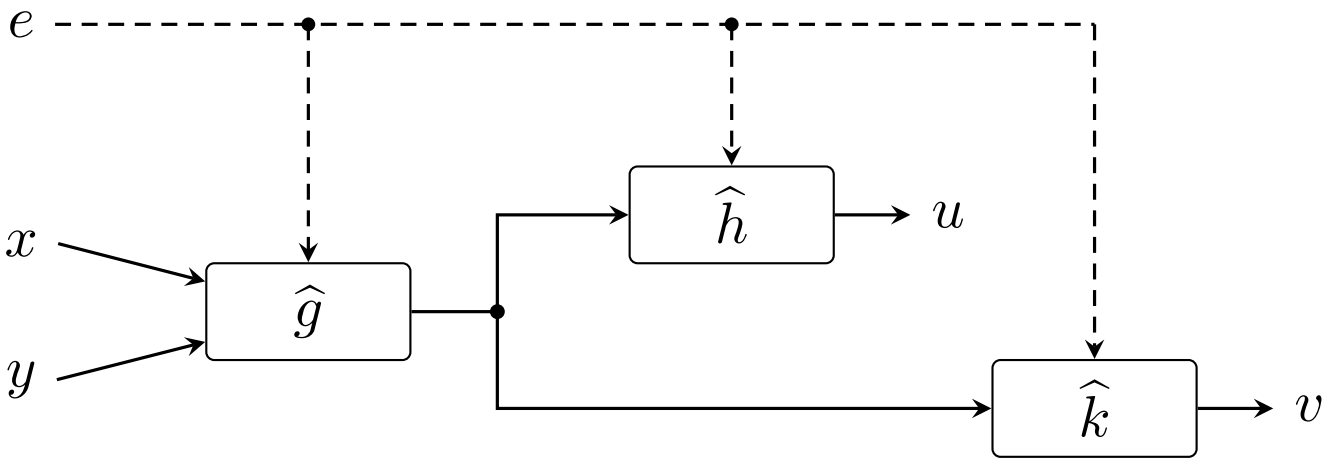

\paragraph{What binary gates can compute.}
With arbitrary gate tables of arity at most two and a direct control
$e$, a circuit with data inputs $x_1,\ldots,x_m$ ($m\ge1$) computes
exactly the functions of the form
\[
                  f(e,\mathbf x)=h(e,x_j)
       \quad\text{for one fixed }j\in\{1,\ldots,m\}.
\]
Indeed, a path traced backwards from the output has at most one
predecessor at each gate after its designated control pin is omitted.
It ends at a particular primary input or at a gate reading only $e$.
Substitution along this path gives the displayed form for all values
of $e$ at once. A bare data wire gives a projection, and a signal
depending only on $e$ can ignore $x_j$. Conversely, the single binary
gate $h$ suffices. If $e$ is guarded with label $\rho$, then
$h(s,z)=\rho(s)$ for every $s\in S$ and $z\in E_k$, so this gate
itself satisfies the required label. With no data inputs a unary
gate on $e$ suffices. The necessity also holds for any restricted
gate library; sufficiency here allows the indicated gate tables.

The data index must be the same on every active layer. For instance,
on $E_3$ one can prescribe output $0$ at $e=0$, $x_1$ at $e=1$
and $x_2$ at $e=2$. Every fixed-control function depends on at most
one data input, but the resulting guarded function has no binary
direct-control circuit.

For higher arities, two elementary fan-in bounds quantify the
dependence of an individual output. Fix $e=c$ and suppose the output
on this layer depends essentially on $q$ data variables. Suppose
each gate has at most $r+1$ pins, including the control, with
$r\ge1$. If the designated output has depth $d$ in a circuit of
$N$ gates, then
\begin{equation}\label{eq:control-cone}
                    q\le r^d,\qquad q\le 1+(r-1)N .
\end{equation}
Indeed, on fixing $e$, each gate reads at most $r$ data sources.
Each primary wire depends on at most one data variable, and the
variables influencing a gate belong to the union of those
influencing its data sources. Induction on depth gives the first
bound, allowing overlaps between these sets. For the second, trace
the output backwards through the data pins. If the resulting graph
has $M$ gates and $t$ distinct primary sources, it is connected
when directions are forgotten. Hence it has at least $M+t-1$ edges,
including repeated wires with multiplicity, and at most $rM$.
Since $q\le t$ and $M\le N$, the claimed bound follows. A bare
output wire satisfies both bounds as well.

In the active median all five readings are essential: with two of the
other four fixed at zero and two at two, the output equals the
remaining reading. With at most two data pins per gate, any
direct-control realisation therefore needs at least four gates and
depth at least three. With only one data pin, even arbitrarily many
layers cannot combine two independent readings. This is the
fixed-control obstruction in Proposition~\ref{prop:direct}.

\section{Recognising guarded tables and synthesising small bases}\label{sec:discussion}

\subsection{Recognising a guard from a truth table}\label{sec:recognition}

The synthesis in Theorem~\ref{thm:basis} takes a control coordinate and
its label as input. If a specification is given by a truth table, both
can be recovered before constructing any gates. Write
$\delta_f(s)=f(s,\ldots,s)$ for $s\in S$. A coordinate $i$ is guarded
if and only if $\delta_f(S)\subseteq S$ and
\[
   f(\mathbf x)=\delta_f(x_i)\qquad
   \text{for every row with } x_i\in S.
\]
Indeed, the diagonal rows determine the only possible label, and the
displayed equalities are precisely its required slices.
First read the diagonal on $S$. If its image lies in $S$, start with
all $n$ candidate coordinates and scan the table, eliminating $i$
whenever a row violates that equality. A diagonal value outside $S$ disqualifies all coordinates at once. The survivors are exactly the
possible control inputs. A rejected coordinate has a witness row.
With a direct-address array on the alphabet and constant-time
access to tuple entries, this takes $O(nk^n)$ time and $O(n+k)$
auxiliary words. If the input supplies constant-time membership and
compact indices for $S$, only $O(n+|S|)$ auxiliary words are needed. Here $k^n$ is the number of rows in the input
representation.

The crossing of two prescribed slices also gives an exact count of
the tables this test accepts. Draganov uses the same crossing argument
for two $B$-unary coordinates \cite[Section~3.4.2, p.~31]{Draganov2018}.
Inclusion--exclusion is used for related families of canalizing
functions in \cite{LiEtAl2013}. Here every level in a fixed $S$
must prescribe an output in that same set.

\begin{proposition}[Guarded truth tables]\label{prop:tablecount}
Let $s=|S|$, $t=k-s$ and $n\ge1$. Then
\[
 |F_S\cap P_k(n)|
 =n s^s k^{t k^{n-1}}
  +s\sum_{j=2}^{n}(-1)^{j+1}\binom{n}{j}
                  k^{t^j k^{n-j}} .
\]
An operation with a nonconstant guard label has exactly one guarded
coordinate.
\end{proposition}
\begin{proof}
For a specified coordinate there are $s^s$ labels. Once one is
chosen, exactly $t k^{n-1}$ rows have free output. Different labels
give different tables, as the diagonal recovers the label.
If coordinates $i\ne j$ are both guarded, fix $x_i=a$ and $x_j=b$
for arbitrary $a,b\in S$. The value in this row equals both
$\rho_i(a)$ and $\rho_j(b)$. Thus both labels are the same constant;
in particular a nonconstant label determines the control coordinate
uniquely. For $j\ge2$ specified guarded coordinates, choose their
common constant in $s$ ways. A row is free exactly when all $j$
coordinates avoid $S$, which leaves $t^j k^{n-j}$ rows. Every
assignment to those rows works. Inclusion--exclusion over the $n$
choices of control proves the formula.
\end{proof}
For example, $k=3$, $n=2$ gives $1377$ binary tables for a singleton
guard and $210$ for a two-level guard. These totals supply the stopping
test for the finite closures below. The command swapping $0$ and $1$
in Example~\ref{ex:median-circuit} also has a unique guarded input:
the command wire can be identified from its input--output table.

\paragraph{Circuit specifications.}
For a succinct input the recognition problem changes. Fix $k$, a
nonempty proper $S$, and a finite functionally complete gate library
on $E_k$. The input consists of a circuit with explicitly listed
primary inputs and one output. Deciding whether its function lies in
$F_S$ is coNP-complete under polynomial-time many-one reductions.
This includes the familiar fixed-clone Boolean setting
\cite{Jerabek2021}; the following direct reduction works on any
such alphabet.

For nonmembership, for each candidate coordinate supply a pair of
input tuples agreeing there at a value in $S$, whose outputs either
differ or have a common value outside $S$. Identical tuples are
allowed. The absence of a witness for a coordinate is exactly the
slice condition. Circuit evaluation verifies the whole certificate
in polynomial time.

For hardness, reduce Boolean circuit unsatisfiability. Choose
$s_0\in S$ and $c\notin S$ as the codes for false and true. A fixed
unary map sends every symbol to one of the codes and fixes both codes.
Run the input Boolean circuit on these encoded data, using fixed
implementations of its gates. With a fresh input $e$, output $c$ if
$e\notin S$ or the Boolean output is true, and $s_0$ otherwise.
All coding and output gates have constant cost over the fixed
complete library. For an unsatisfiable instance, $e$ guards the
output with constant label $s_0$. A satisfying assignment gives
output $c\notin S$ at $e=s_0$, excluding $e$ as a control.
Every data coordinate can also be excluded by setting it to $s_0$
and choosing $e=c$. This proves the reduction. If the input library
were itself contained in $F_S$, closure would make the membership
question automatic.

\subsection{Gate libraries and synthesis cost}

For proper $S$, at most three gate types of arity at most two suffice
under ordinary composition. When $|S|\ge3$, Theorem~\ref{thm:binary-basis}
attains the minimum size and the minimum maximum arity with the same
basis. For $|S|=1,2$ the minimum can be smaller.
For $k\ge4$ and $|S|=1,2$, the bounds here leave open whether a
single generator or two generators, respectively, always suffice.
For $|S|\ge3$ the matching lower bound makes the exhibited triple
irredundant. If the original control wire must enter every gate,
Proposition~\ref{prop:direct} gives the sharp arity bound three.
The direct lift preserves the original operation nodes and the
sharing of their outputs. Draganov uses a common input along a chain
of ternary gates for the full blocker clone
\cite[Fig.~2.3]{Draganov2018}.

On $E_3$, write a binary table by rows, in the order $0,1,2$ for both
arguments. For $S=\{0\}$, the single operation $(000,020,201)$
generates $F_S$. For $S=\{0,1\}$, the pair $(100,100,102)$ and
$(000,000,020)$ generates $F_S$. To verify this, start with the two
binary projections. In each round adjoin $h(p,q)$ pointwise for each
listed generator $h$ and each pair of tables $p,q$ from the preceding
round. Six rounds give 1377 and 210 tables, respectively. These exhaust
the binary part of $F_S$ by Proposition~\ref{prop:tablecount}. Thus $J,H,G$ of
Theorem~\ref{thm:binary-basis} occur in each case, proving generation
in all arities. Both sizes are minimal. Projections alone cannot
generate the first table. In the second case the diagonal labels must
generate both a transposition and a non-invertible map on $S$.
These examples determine the minima only on $E_3$.

The explicit gate count comes from the first part of the proof of
Theorem~\ref{thm:binary-basis}, with each test $\tau_a$, write $W_b$
and unary label extension available as a single gate. For each of the
$(k-|S|)k^{n-1}$ active tuples of an $n$-ary operation we use $n$
tests, $n-1$ gates to combine them, and one write. Sharing the initial
label extension gives at most $1+2n(k-|S|)k^{n-1}$ gates. Each gate
output in this construction equals $\rho(e)$ on the guarded layers.

In the basis $J,H,G$, the intermediate signals used to implement
a test or a write may carry other labels. For fixed $k,S$, there are
only finitely many auxiliary tests, writes and label extensions.
Their circuits over $J,H,G$ have bounded size, so replacing each
gate and sharing its output costs a factor depending only on $k,S$.
The same reasoning applies to a fixed finite lifted basis. This argument gives no optimal simulation constant. Determining the
size cost of forbidding sharing requires a separate formula analysis.

\subsection{Typical and worst-case circuit size}\label{sec:typical-size}

For fixed $k$ and a nonempty proper $S$, the truth-table synthesis
above has a smaller order of growth if subcircuits for equal
restricted truth tables are shared. The corresponding Boolean
upper and lower bounds for unrestricted functions are classical
\cite{Muller1956,Lupanov1958}. For ambient many-valued synthesis,
Orlov studies basis-dependent circuit complexity for $k$-valued
functions \cite{Orlov1998}. We give the argument on $E_k$ to
identify which part persists when every gate must also satisfy a
prescribed guard.

\begin{proposition}[Circuit size in the guarded class]\label{prop:size-order}
Fix $k\ge2$, $\varnothing\ne S\subsetneq E_k$, and let $n$ tend
to infinity. Over any fixed finite generating set of $F_S$, the
maximum minimum gate count of an $n$-ary member is
$\Theta(k^n/n)$. The same order holds for a proportion tending to one
of the members, with the uniform distribution on truth tables. Both
statements also hold under direct control over the fixed library of
labelled lifts of all unary maps, minimum and maximum. In this model
one may choose a guarded coordinate and its label for each function,
and every gate receives that coordinate and has that label.
Circuits have unrestricted fan-out and one output.
\end{proposition}

\begin{proof}
Set $M=(k-|S|)k^{n-1}$. Even after fixing the control coordinate
and its label there are $k^M$ tables, since the remaining $M$ rows
have arbitrary entries. Consider any fixed, nonempty finite gate
library of cardinality $b$ and maximum arity $a$. The number of
functions computed by circuits with at most $m$ gates is bounded by
\[
                 (m+1)(n+m)\,\bigl[b(n+m)^a\bigr]^m .
\]
We choose the length of a topological list, its output wire, and a
gate type and ordered sources at each position. The count includes
projections and overcounts lists with equivalent outputs. Take
$m=\lfloor M/(4(a+1)n)\rfloor$. For all sufficiently large $n$ we
have $n+m\le k^n$, $b\le k^n$ and $2n\le M/4$. The base-$k$
logarithm of the displayed bound is at most $2n+(a+1)nm\le M/2$.
Consequently at most a fraction $k^{-M/2}$ of the guarded operations
has a circuit this small. This argument applies also when the wiring
is restricted further.

For the upper bound, first build an ordinary circuit for an arbitrary
$n$-ary table $f$ over all unary maps, minimum and maximum. These
operations implement a $k$-way selector at constant cost for fixed
$k$: for $a\in E_k$ take $\delta_a(z)=k-1$ if $z=a$ and $0$
otherwise. Then $\max_{a\in E_k}\min(\delta_a(z),v_a)=v_z$.
The maximum is implemented by $k-1$ binary gates. Constant wires
can be obtained once using constant unary maps on a primary input.

For large $n$ put $d=\lfloor\log_k(n/2)\rfloor$. Divide the inputs
into a prefix of length $n-d$ and a suffix of length $d$. Build one
copy of each possible $d$-ary function on the suffix. A full
$k$-way decision tree of depth $d$, with constants at its leaves
and a selector at each internal node, costs $O_k(k^d)$ gates per
function. For the prefix use one further decision tree of depth
$n-d$. At its leaf for a word $u$, use the existing wire for
$f(u,\cdot)$; all prefixes with the same restricted table can reuse
that wire. The combined circuit computes $f$ and has size
\[
       O_k\!\left(k^d k^{\,k^d}+ k^{\,n-d}\right)
                  = O_k(k^n/n).
\]
Indeed, $n/(2k)<k^d\le n/2$, so the first term is at most
$(n/2)k^{n/2}$ and the second is less than $2k\,k^n/n$.

Now let $f$ be guarded. Lift the circuit once at each gate using
the chosen control and label, as in Section~\ref{sec:compile}.
The gate count and all shared references survive, and every gate
now gives the prescribed value on each guarded layer. Under ordinary
composition, each member of this finite lifted library has a fixed
implementation in any chosen finite generating set of $F_S$,
including the three operations of Theorem~\ref{thm:binary-basis}.
Replacing gates and sharing each replacement output multiplies the
size by at most a constant depending on the fixed libraries. The
internal wires of these replacements need not carry the common label.
Together with $M=(1-|S|/k)k^n$, the counting bound proves both
claims.
\end{proof}

\section{A ternary transmission profile for a train uplink}\label{sec:rail}

An on-board aggregator receives telemetry and forwards it over a cellular
uplink as a train moves between base stations. Esin and Kalimulina
model the aggregation and transmission stages as a tandem queue in
which a three-state coverage process changes the service rate, with
slower transmission under weak coverage and a service interruption
during an outage~\cite{EsinKalimulinaQueue2026}. Their subsequent
study of a periodic uplink uses estimates of queue performance to
drive admission and handover decisions~\cite{EsinKalimulinaSpectral2026}.
Here we specify a combinational circuit for selecting one of three
transmission profiles at a decision epoch.

Let $x_1,\ldots,x_5$ be the most recent five quantised observations
supplied by the link monitor. Encode outage, weak coverage and good
coverage by $0,1,2$, respectively. Use the same ordered alphabet for the
requested transmission profile: $0$ holds the queued traffic,
$1$ requests a reduced rate and $2$ requests the normal rate.
A separate command $e$ selects the policy. At $e=0$ the operator
requests a fixed reduced rate, at $e=1$ a hold, and at $e=2$
the circuit chooses the median of the observations. Thus the two
forced commands have the label $\rho(0)=1$, $\rho(1)=0$ of
Example~\ref{ex:median-circuit}. In particular, a control symbol and
an observation with the same code have different meanings.

For $(x_1,\ldots,x_5)=(0,2,2,1,2)$, the active computation in
Figure~\ref{fig:median} gives $L=1$, $H=2$, and
$D=\max(1,\min(2,2))=2$. The two fixed commands give $D=1$ and
$D=0$, respectively. The point of guarding internal signals is
observable at an interface: if a diagnostic port exposes $L$ or $H$
as a provisional profile, it too must report the forced profile during
an override. A final output selector alone would allow that port to
continue reporting a data-dependent value. This is a design
specification for a possible interface. The two cited system studies
supply the setting and the coverage states. Sampling, storage,
throughput and delay belong to the surrounding system.

\section{Formal verification}\label{sec:formal}

The public proof archive for the main algebraic results is
\doi{10.5281/zenodo.24750473} \cite{KalimulinaLean2026}.
Zenodo supplies the ZIP, the Lean~4.36.0 toolchain specification
and both pinned Lake manifests. The private development repository
and its archived revision are
\begin{center}\small
\url{https://github.com/ElmiraYuK/jmvlsc-guarded-clones-lean}\\
\href{\FormalizationURL}{\texttt{10dfcff1ac3a9861f69f4ebd2a0ce2883abe0f02}}.
\end{center}
A reader can reproduce the checks from the public ZIP.

The distinction between the wiring models is explicit in the code:
ordinary generation permits an intermediate wire in any argument,
whereas the direct-control program carries a primary input into each
gate. In Lean, \texttt{FS S n f} asserts the existence of a guarded
coordinate. Quantifying over every generating family permits the
exclusion of two-generator bases to cover operations of arbitrary arities.
The exhaustive binary-table calculations certify the two small bases
on $E_3$ in Section~\ref{sec:discussion}.

The file \nolinkurl{Guarded/WorkedExamples.lean} checks the ten
protected signals and the two intermediate order statistics of the
median. The four ancillary files distributed with this preprint import
the archived definitions. This lets \texttt{CircuitCost.lean} prove its
depth and pin identities for the same graph transformation that has
already been verified to preserve outputs. From the root of the
unpacked ZIP, run \texttt{./verify.sh}. Then run \texttt{lake env lean}
followed by the path of each ancillary file. The release script
itself checks v1.0.0. The command \texttt{python3 checks/rounds.py}
reproduces the finite closure counts independently.

\subsection*{Proof index and logical dependencies}\label{sec:proof-index}

Version 1.0.0 of \emph{Finite bases and circuits for guarded classes of
many-valued logic: Lean proofs}, by Elmira Yu.~Kalimulina, formalises the
journal manuscript \emph{Finite Bases for Parameterised Guarded Classes
of \(k\)-Valued Logic Functions}~\cite{KalimulinaLean2026}.
The table locates the archived proofs used in the present preprint.
All declaration names below begin with \texttt{Guarded.}
Modules beginning with \texttt{JMVLSC.} are in the
\texttt{MathlibProofs} subproject. Module dots correspond to directory
separators in the source tree.

\begingroup
\small
\newcommand{\maprow}[2]{\noindent
  \parbox[t]{.205\linewidth}{\raggedright #1}\hfill
  \parbox[t]{.76\linewidth}{\raggedright #2}\par\smallskip}
\maprow{Exclusion\\(Prop.~\ref{prop:FS-exclude})}{
  \nolinkurl{excludes_majority} and \nolinkurl{excludes_choice}
  in \nolinkurl{Guarded.Structure}. Both use a member of \(S\) and
  the existence of a carrier value different from any specified value.}
\maprow{Lifted basis\\(Thm.~\ref{thm:basis})}{
  \nolinkurl{lifting_iff} in \nolinkurl{Guarded.Lifting} assumes the
  ambient gates generate every positive-arity operation.
  In \nolinkurl{JMVLSC.LiftCounts}, \nolinkurl{LiftCounts.lifts_card_le}
  and \nolinkurl{LiftCounts.lifts_arity_le} bound a finite lifted
  family; \nolinkurl{LiftCounts.standard_finite_basis} gives the
  cardinality and arity bounds for the explicit library on \(E_k\).}
\maprow{Two absorbing levels\\(Cor.~\ref{thm:intersections})}{
  For distinct levels, \nolinkurl{intersection_lifts} in
  \nolinkurl{Guarded.Structure} handles the explicit ambient library.
  The same module contains \nolinkurl{fixed_lifting} for any complete
  ambient library, \nolinkurl{identity_binary} for a proper guard and
  \nolinkurl{identity_full} for the full guard.}
\maprow{Ordinary bases\\(Thm.~\ref{thm:binary-basis})}{
  In \nolinkurl{JMVLSC.BinaryBasis}, \nolinkurl{BinaryBasis.upper}
  covers every nonempty proper guard on a finite carrier, including
  one or two levels. \nolinkurl{BinaryBasis.arity_two} exhibits an
  obstruction to generation by essentially unary operations.
  \nolinkurl{BinaryBasis.exact_three} combines the binary upper bound
  with the unrestricted lower bound for \(|S|\ge3\).
  For \(S=E_k\), \nolinkurl{FullBasis.exact_two} (\(k=2\)) and
  \nolinkurl{FullBasis.exact_three} (\(k\ge3\)) are in \nolinkurl{JMVLSC.FullBasis}.}
\maprow{Relations\\(Cor.~\ref{thm:relations})}{
  \nolinkurl{cross_characterization} in \nolinkurl{Guarded.Cross}
  gives the description by all crosses. \nolinkurl{fs_preserves_cross}
  and \nolinkurl{fs_of_preserves_own_cross} give the arity-specific test.
  In \nolinkurl{Guarded.FiniteRelation},
  \nolinkurl{proper_not_finitelyRelated} proves the obstruction by
  interpolation for any \(s\in S,\ c\notin S\), in particular on a
  two-element carrier. \nolinkurl{finitelyRelated_iff_full} gives the
  dichotomy for nonempty \(S\). The alternative proof
  \nolinkurl{Retraction.proper_not_finitelyRelated_via_retraction}
  in \nolinkurl{Guarded.Retraction} uses this proved two-point case.}
\maprow{Direct control\\(Prop.~\ref{prop:direct})}{
  \nolinkurl{Circuit.direct_circuit} in \nolinkurl{Guarded.Circuit}
  builds a wired term given its guarded coordinate and label.
  \nolinkurl{Circuit.no_binary_direct_min} rules out every output of
  every binary direct-control program on the lifted minimum, assuming
  \(k\ge2\) and an active level. \nolinkurl{Sharing.correct} in
  \nolinkurl{Guarded.Sharing} proves semantic preservation for an
  acyclic gate list with repeated references.}
\maprow{Table synthesis\\(Discussion)}{
  \nolinkurl{GateCount.compiled_count_and_correct} in
  \nolinkurl{JMVLSC.GateCount} proves correctness and the exact compiled
  count \(1+2n(k-|S|)k^{n-1}\) for \(n\ge1\), a proper nonempty guard
  and its designated control. Tests, writes and a label extension are
  the primitives counted here.}
\maprow{Small bases\\(\(E_3\))}{
  \nolinkurl{Small.one_complete} and \nolinkurl{Small.two_complete}
  in \nolinkurl{Guarded.SmallBases} prove generation in every arity;
  \nolinkurl{Small.singleton_needs_generator} and
  \nolinkurl{Small.pair_needs_two} give minimality. In
  \nolinkurl{Guarded.RoundCheck}, \nolinkurl{RoundCheck.singleton_records}
  and \nolinkurl{RoundCheck.pair_records} verify the certificates;
  \nolinkurl{RoundCheck.singleton_card} and \nolinkurl{RoundCheck.pair_card}
  check the exact binary counts by kernel reduction.}
\endgroup

For example, the lower-bound clause of \nolinkurl{BinaryBasis.exact_three}
quantifies over every generating family \(B\) and all arity-tagged
operations \(p,q\); it denies that every member of \(B\) is \(p\) or \(q\).
In \nolinkurl{fs_of_preserves_own_cross}, \(f\) and the detecting cross
share the same arity parameter \(n\): the hypothesis is preservation of
the \(2n\)-ary relation \(R_n\). To print the full types, save the
following as \texttt{Signatures.lean} in \texttt{MathlibProofs} and run
\texttt{lake env lean Signatures.lean} there after the release build.
{\small
\begin{verbatim}
import JMVLSC
#check Guarded.lifting_iff
#check Guarded.BinaryBasis.exact_three
#check Guarded.fs_of_preserves_own_cross
#check Guarded.Retraction.proper_not_finitelyRelated_via_retraction
#check Guarded.Circuit.no_binary_direct_min
\end{verbatim}
}

The release's \texttt{\#audit\_guarded} command collects the transitive
axioms of every local theorem in the imported \texttt{Guarded} and
\texttt{JMVLSC} modules. It accepts only \texttt{propext},
\texttt{Classical.choice} and \texttt{Quot.sound}. The two audit runs
checked 325 and 455 declarations, respectively; the larger count
includes the core. For example, \nolinkurl{BinaryBasis.exact_three}
uses all three, \nolinkurl{BinaryBasis.arity_two} uses only
\texttt{propext}, and the four finite certificate checks listed above
use none. The archived sources contain no \texttt{native\_decide}
invocation. The exhaustive table certificates use
\texttt{decide +kernel}; the independent Python calculation is a
second implementation.

The preprint supplies additional sources in \texttt{anc/}. Its Boolean
threshold witness in \nolinkurl{ArityCross.lean} preserves \(R_d\) for
every \(d<n\) and fails \(R_n\). The diagonal criterion and crossing
identity are in \nolinkurl{GuardRecognition.lean}. The exact pin count
and preservation of signal depths are in \nolinkurl{CircuitCost.lean}.
The worked trace and the obstruction to binary direct control for the
median profile are in \nolinkurl{RailProfile.lean}.
The inclusion--exclusion formula, recognition running time, general cone
bounds and asymptotic circuit-size estimates have proofs in the text.
For the full dependency report on a declaration, append
\texttt{\#print axioms} followed by its qualified name to the
corresponding check file.

\section*{Nomenclature}
\begin{description}[leftmargin=2.5cm,style=nextline,noitemsep,parsep=0pt]
\item[$E_k,\ S$] chain $\{0,1,\dots,k-1\}$ and non-empty guard set;
\item[$P_k(n),\ P_k$] $n$-ary operations on $E_k$ and the full clone;
\item[$\pi_i^{(n)},\ \operatorname{ar}(f)$] $i$th projection of arity $n$ and arity of $f$;
\item[{$[G],\ \mathcal G_k$}] clone generated by $G$ and a finite basis of $P_k$;
\item[$F_a,\ F_S$] one-level absorbing class and $S$-guarded class;
\item[$\rho,\ \operatorname{id}_S,\ \widetilde\rho$] guard label, identity on $S$ and extension of $\rho$ fixing $E_k\setminus S$;
\item[$\mathcal H$] generators of the monoid of maps $S\to S$;
\item[$\Gamma_{S,\rho},\ \Gamma_S$] labelled binary guard and its identity-label case;
\item[$\Lambda_{S,\rho}(g)$] labelled lift of the operation $g$;
\item[$\mathcal B_S$] basis of $F_S$ using all labels on $S$;
\item[$T_\rho(t)$] transformed term obtained by lifting the operations in $t$;
\item[$J,H,G$] generators of $F_S$ for proper $S$ in Theorem~\ref{thm:binary-basis};
\item[$\delta_f$] diagonal label $s\mapsto f(s,\ldots,s)$ on $S$;
\item[$\tau_a,\ W_b,\ M_A$] binary test, update and exact-tuple marker;
\item[$\Delta_S,\ R_d$] partial diagonal on $S$ and its $d$-dimensional cross;
\item[$Q_m(a)$] $m$-tuples having an entry equal to $a$;
\item[$\operatorname{Pol}(\mathcal R)$] operations preserving all relations in $\mathcal R$;
\item[$\varphi$] $k$-way multiplexer $\varphi(y,x_0,\dots,x_{k-1})=x_y$.
\end{description}

\section*{Author information}
Anton A. Esin: ORCID 0009-0007-0680-8288.\\
Elmira Yu. Kalimulina: ORCID 0000-0001-7158-040X.

\section*{Acknowledgements}
We thank the anonymous referee for suggesting the direct lifting
argument and for comments that improved the exposition. AI tools assisted
in writing Lean code and  checking proofs.
\bibliographystyle{unsrtnat}
\bibliography{bibliography}

\end{document}